\documentclass[12pt,twoside,reqno]{amsart}
\usepackage{pifont}
\usepackage{amsmath}
\usepackage{amsthm}
\usepackage{amsfonts}
\usepackage{amssymb}
\usepackage{latexsym}
\usepackage{amstext}
\usepackage{array}
\usepackage{graphicx}
\usepackage{mathrsfs}
\usepackage{color}
\usepackage{extarrows}

\date{}
\allowdisplaybreaks[4] \footskip=15pt
\renewcommand{\uppercasenonmath}[1]{}

\newtheorem{thm}[subsection]{Theorem\;}
\newtheorem{cor}[subsection]{Corollary\;}
\newtheorem{Def}[subsection]{Definition\;}
\newtheorem{lem}[subsection]{Lemma\;}
\newtheorem*{rem}{Remark\;}

\newtheorem{prop}[subsection]{Proposition\;}
\newtheorem{exm}[subsection]{Example\;}
  
\newcommand{\bthm}{\begin{thm} }
	\newcommand{\ethm}{\end{thm} }
\newcommand{\bpro}{\begin{prop}}
	\newcommand{\epro}{\end{prop}}
\newcommand{\bdf}{\begin{Def}}
	\newcommand{\edf}{\end{Def}}
\newcommand{\bexm}{\begin{exm}}
	\newcommand{\eexm}{\end{exm}}
\newcommand{\blem}{\begin{lem}}
	\newcommand{\elem}{\end{lem}}
\newcommand{\bpf}{\begin{proof}\;}
	\newcommand{\epf}{\end{proof}}
\newcommand{\bcor}{\begin{cor}}
	\newcommand{\ecor}{\end{cor}}
\newcommand{\ba}{\begin{array}}
	\newcommand{\ea}{\end{array}}
\newcommand{\bea}{\begin{eqnarray}}
	\newcommand{\eea}{\end{eqnarray}}

\newcommand{\brem}{\begin{remark}}
	\newcommand{\erem}{\end{remark}}

\def\N{\mathbb{ N}}

\begin{document}

	\begin{center}
		
		{\large  \bf \text{On the sumsets of powers of matrices over finite fields }\footnote {Supported by NSFC (Nos. 12071209, 12231009).}}
		\\
		\vskip 0.8cm{\small   Yifan Luo $^{a,}$ \footnote{Corresponding author.\\ \indent E-mail addresses: 602022210010@smail.nju.edu.cn (Y. Luo),\; 864157905@qq.com (Y. Gao),\; qingzhji@nju.edu.cn (Q. Ji)}, \ \ Yang Gao $^b$\ \ and\ \     Qingzhong Ji $^c$}\\
		{\small 
		$^a$ Jiangsu Police Institute, Nanjing 210031, P. R. China\\
		$^b$ School of Mathematics and Statistics, Huaiyin Normal University, Huaian, Jiangsu 223001, P. R. China\\
			$^c$ School of Mathematics, Nanjing University, Nanjing
			210093, P. R. China\\
			}
		\vskip 3mm
	\end{center}

	{\bf Abstract:}  {\small 
		Let $\mathbb{F}_q$ be a finite field with $q$ elements and let $k$ be a
	positive integer.  For any $A\in M_{m\times n}(\mathbb{F}_q)$, we give an
	exact formula for the number of solutions of $x_1+\cdots+x_k=A$ with
	$x_1,\dots,x_k\in M_{m\times n}(\mathbb{F}_q)$ all of the same rank.
	For $m=n$ we reduce the count of $x_1^e+\cdots+x_k^e=A$, where the
	$x_i$ run over a union of similarity classes in $M_n(\mathbb{F}_q)$, to a
	finite sum of matrix Gauss sums.  As a special case we obtain a closed
	formula for the number of solutions of
	$x_1^2+\cdots+x_k^2=\mu I$ ($\mu\in\mathbb{F}_q$) over
	$M_{2\times 2}(\mathbb{F}_q)$, and use it to compute the additive energy
	of the square sumset and to show that the representation numbers are
	equidistributed in quadratic mean.
		}

	\section{Introduction and main results}
	Let $R$ be a finite ring with $1\in R,$ and let $R^*$ denote the multiplicative group
	of units in $R.$ Let $e,$ $k$ be integers with $e\geqslant 1,$ $k \geqslant 1.$ Let $\sharp S$ denote the cardinality
	of a finite set $S.$  For any $c\in R$ and a subset $U\subset R,$ we define
	$$N _{e,k}(R;U,c)=\sharp \left\{(x_1,x_2,\dots,x_k)\in U^k \ \bigg{|}\ \sum\limits_{i=1}^{k}x_i^e=c\right\}.$$
	
	For a positive integer $n,$ let $\mathbb{Z}/n\mathbb{Z}$ be the ring of residue classes modulo $n.$ In 1926, Brauer {\rm\cite{AB}} gave a  formula for $ N_{1,k}(\mathbb{Z}/n\mathbb{Z};(\mathbb{Z}/n\mathbb{Z})^*,c).$
In 2000, Deaconescu {\rm\cite{MD}} gave a new proof of the formula for $ N_{1,2}(\mathbb{Z}/n\mathbb{Z};(\mathbb{Z}/n\mathbb{Z})^*,c)$ by using the
multiplicativity of $N_{1,2}(\mathbb{Z}/n\mathbb{Z};(\mathbb{Z}/n\mathbb{Z})^*,c)$ with respect to $n.$ In 2009,
Sander {\rm\cite{JS1}} gave a generalization of the above result. In fact, for any integer $c,$ he determined the number of representations of $c$ as a sum of two units (two nonunits,  a unit and a nonunit respectively) in $\mathbb{Z}/n\mathbb{Z}.$

	For a finite ring $R$ with identity $1,$ a unit $u\in R^*$ is called an exunit if $1-u\in R^*.$
	We write $R^{**}$ for the set of all exunits of $R.$ In 2017, Yang and Zhao {\rm\cite{QQ}} gave an explicit formula for $N _{1,k}(R;R^{**}, c)$
	with $R =\mathbb{Z}/n\mathbb{Z}.$
	In 2018, Miguel {\rm\cite{CM}} generalized the Yang-Zhao results to any finite commutative ring $R$ with identity. In 2019, Hu and Sha {\rm\cite{HS}} studied the additive and multiplicative structures of the exceptional units in finite commutative rings.
	In 2024,  Zhao {\rm\cite{JZ2}} gave another formula for $N_{1,k}(\mathbb{Z}/n\mathbb{Z};(\mathbb{Z}/n\mathbb{Z})^{**},c).$

	For the case $e\ge2,$ in 2015, Yang and Tang {\rm\cite{QM}} gave the formula for \\
	$N _{2,2}(\mathbb{Z}/n\mathbb{Z};(\mathbb{Z}/n\mathbb{Z})^*,c).$ In 2017, using graph theory, Mollahajiaghaei {\rm\cite{MM}} gave the formula for  $N _{2,k}(\mathbb{Z}/n\mathbb{Z};(\mathbb{Z}/n\mathbb{Z})^*,c).$ In 2021, Zhao~{\rm\cite{JZ}} studied the case $e=3$ and gave the formula
	for $N_{3,k}(\mathbb{Z}/n\mathbb{Z};(\mathbb{Z}/n\mathbb{Z})^{*},c).$ In 2023, Feng and Hong {\rm\cite{FH}} gave the formula for $N _{2,k}(\mathbb{Z}/n\mathbb{Z};(\mathbb{Z}/n\mathbb{Z})^{**},c).$

	Let $\mathbb F_q$ be the finite field with $q=p^f$ elements ($p$ prime). In this paper, we shall extend the above results to $M_{m\times n}(\mathbb{F}_q),$ the ring of matrices over $\mathbb{F}_q.$  w.l.o.g., assume $m\leqslant n$ in this paper.  For convenience, denote by 
	$$M_{m\times n}=M_{m\times n}(\mathbb{F}_q),\,M_{m\times n, u}:=\left\{x\in M_{m\times n}\ \big{|}\ \text{rank}(x)=u\right\},$$
	and $M_{n}=M_{n\times n},\,M_{n,u}=M_{n\times n,u}.$
	Specifically, $M_{n, n}={\rm \mathrm{GL}}_n({\mathbb{F}_q}),$ i.e., the general linear group over $\mathbb{F}_q.$ 
	
	Let $a,b$ be integers with $b\geqslant 0$ and let $f$ be a positive integer. The $f$-binomial coefficient 
	is defined as
	$$\binom{a}{b}_f=\frac{(a)_f(a-1)_f\cdots(a-b+1)_f}{(b)_f!},$$
	where 
	$$(a)_f=
	\left\{\begin{array}{ll}a, &\text{if}\  f=1,\\[10pt]
		\frac{f^a-1}{f-1},&\text{if}\  f>1,\end{array}
	\right.
	$$
	and $(0)_f!=1,\,(b)_f!=(1)_f(2)_f\cdots(b)_f$ when $b\geqslant 1.$ For $a\geqslant b,$ it is easy to see that $\binom{a}{b}_f$ is a polynomial of
	degree $b(a-b)$ in $f$ which evaluates at $f=1$ to the usual binomial coefficient $\binom{a}{b}.$ 
	
	In 2025, our earlier work {\rm\cite{LLJ}} gave the formula for $N _{1,k}(M_{2};M_{2,2},A)$
	and studied the case of $n\geqslant 2.$ 
	In this paper, we shall give the formula for $N _{1,k}(M_{m\times n};M_{m\times n,u},A).$ 
	Our first result is the following:
	\vskip 0.5 cm
	\begin{thm}\label{1.1}
		Let $k\in\N^*,$ $u,r\in\N$ with $ 0\leqslant u,r\leqslant m,$ and let $A\in M_{m\times n,r}.$   Then we have 
		\begin{align*}
			N _{1,k}(M_{m\times n};M_{m\times n,u},A)&=\frac{1}{q^{mn}}\sum\limits_{i=0}^{m}\left(\sum\limits_{j=0}^{m}(-1)^{u-j}q^{jn+\binom{u-j}{2}}\binom{m-j}{m-u}_q\binom{m-i}{j}_q\right)^k\\
			&\;\;\;\;\;\;\;\;\;\;\;\;\;\;\;\;\cdot \left(\sum\limits_{l=0}^{m}(-1)^{i-l}q^{ln+\binom{i-l}{2}}\binom{m-l}{m-i}_q\binom{m-r}{l}_q\right).
		\end{align*}
	\end{thm}
	\vskip 0.5 cm
	
	\bexm
	
	For the case $q=2,n=m=2,u=2,k=2$ and $A=O$ (the zero matrix), by the formula in Theorem~\ref{1.1}, we have 
	$$N _{1,2}(M_2;M_{2,2},O)=\frac{1}{16}(36+36+24)=6.$$
	In fact, the  equation 
	$$x_1+x_2=O,\ \ \ x_1,x_2\in M_{2,2}$$ 
	has six solutions: 
	$$\begin{array}{ccc}\left(\begin{bmatrix}
			1&0\\
			0&1
		\end{bmatrix},\begin{bmatrix}
			1&0\\
			0&1
		\end{bmatrix}\right),& 
		\left(\begin{bmatrix}
			1&1\\
			0&1
		\end{bmatrix},\begin{bmatrix}
			1&1\\
			0&1
		\end{bmatrix}\right),&
		\left(\begin{bmatrix}
			1&0\\
			1&1
		\end{bmatrix},\begin{bmatrix}
			1&0\\
			1&1
		\end{bmatrix}\right),\\[15pt]
		\left(\begin{bmatrix}
			0&1\\
			1&0
		\end{bmatrix},\begin{bmatrix}
			0&1\\
			1&0
		\end{bmatrix}\right),&
		\left(\begin{bmatrix}
			1&1\\
			1&0
		\end{bmatrix},\begin{bmatrix}
			1&1\\
			1&0
		\end{bmatrix}\right),&\left(\begin{bmatrix}
			0&1\\
			1&1
		\end{bmatrix},\begin{bmatrix}
			0&1\\
			1&1
		\end{bmatrix}\right).
	\end{array}
	$$ 
	\eexm
	\vskip 0.5 cm
	Next, we turn to the case of square matrices. 
	Let $\psi$ be the canonical additive character of $\mathbb{F}_q,$ i.e.,
	$$\psi(x)={\rm exp}\left(\frac{2\pi {\rm i}}{p}{\rm tr}_{\mathbb{F}_q/\mathbb{F}_p}(x)\right),\  x\in \mathbb{F}_q.$$
Let
\[
\eta : \mathbb{F}_q \to \{0, \pm 1\}
\]
be the quadratic character of $\mathbb{F}_q,$ namely
\[
\eta(a) = \begin{cases}
	0, & a = 0, \\
	1, & a \in (\mathbb{F}_q^*)^2, \\
	-1, & a \notin (\mathbb{F}_q^*)^2.
\end{cases}
\]
Let $O$ be the zero matrix and $I$ be the identity matrix in $M_2.$ Our second result is:
	\vskip 0.5 cm
	\begin{thm}\label{1.3}
		Let $\mathbb{F}_q$ be a finite field of $q$ elements with $q$ odd. For any $k\in\mathbb{N}^*$ and $\mu \in \mathbb{F}_q^*,$ we have
		$$N _{2,k}(M_2; M_2, O)=\left\{
		\begin{array}{ll}
			\frac{1}{q^4}\left(q^{4k}+q^{3k+3}-q^{3k}-q^{2k+2}+q^{2k+1}\right)
			,&\text{if}\ k\ \text{is\;odd,}\\[12pt]
			\frac{1}{q^4}\left(\begin{array}{l}q^{4k}+q^{3k+3}-q^{3k}+q^{2k+4}-2q^{2k+3}\\+q^{2k+1}+q^{2k+\frac{k}{2}+1}(q^2-1)\eta(-1)^{\frac{k}{2}}\end{array}\right)
			,&\text{if}\ k\ \text{is\;even,}\\
		\end{array}\right.$$
		and

		$$N _{2,k}(M_2; M_2, \mu I)=\left\{
		\begin{array}{ll}
			\frac{1}{q^4}\left(\begin{array}{l}q^{4k}+q^{3k+3}-q^{3k}+q^{2k+1} \\+\eta(-1)^{\frac{k+3}{2}}\eta(\mu)\,q^{\frac{5k+3}{2}}(q+1)\end{array}\right)
			,&\text{if}\ k\ \text{is\;odd,}\\[12pt]
			\frac{1}{q^4}\left(\begin{array}{l}
				q^{4k}+q^{3k+3}-q^{3k}-\eta(-1)^{k/2}\,q^{\frac{5k+2}{2}}(q+1) \\-q^{2k+3}+q^{2k+2}+q^{2k+1}\end{array}
			\right)
			,&\text{if}\ k\ \text{is\;even.}\\
		\end{array}\right.$$

	\end{thm}
	\vskip 0.5 cm
	\bexm
	Let $q$ be odd and $k=1.$  For any $A\in M_2,$ we have $A^2=O$ if and only if $A=O$ or $A\sim\begin{bmatrix}
		0&1\\
		0&0
	\end{bmatrix}.$ \medskip It is easy to calculate  that there are $q^2-1$ matrices $A\in M_2$ such that $A\sim\begin{bmatrix}
		0&1\\
		0&0
	\end{bmatrix}.$ \medskip  Hence the number of the solutions of the equation $A^2=O$ is  $1+(q^2-1)=q^2,$ which is consistent with Theorem~{\rm \ref{1.3}}. For any $A\in M_2,$ we have $A^2=I$ if and only if $A=I,-I$ or $A\sim\begin{bmatrix}
	1&0\\
	0&-1
	\end{bmatrix}.$ \medskip  Hence the number of the solutions of the equation $A^2=I$ is  $2+q(q+1)=q^2+q+2,$ which is also consistent with Theorem~{\rm \ref{1.3}}.
	\eexm

This paper is organized as follows: In Section~\ref{s2},we present a collection of essential tools and foundational results required for our proofs.
In Section~\ref{s3}, we prove Theorem~\ref{1.1} by Fourier inversion.
In Section~\ref{s4}, we rewrite the count $N_{e,k}(M_n;\mathbb U,A)$ as a
sum of Gauss sums over similarity classes (Lemma~\ref{4.1}). In Section~\ref{s5}, we specialise to $(n,e,\mathbb U)=(2,2,M_2)$,
plug in the Gauss sum values, and prove Theorem~\ref{1.3}.  In
Section~\ref{s6}, for odd $q$, we compute the additive energy of the
square sumset and show it is equidistributed in quadratic mean; the
cases $p=2$ and the exunit count are left to two remarks at the end.
	\vskip 0.5 cm

	\section{Preliminaries}\label{s2}

	First, we consider the Gauss sum over $M_{m\times n}.$
	Let $\mathbb{S}$ be a subset of $M_{m\times n}$ and let $\psi$ be the canonical additive character of $\mathbb{F}_q.$  For any $A\in M_{m\times n},$ define
	$$G_{m\times n}(\mathbb{S},A):=\sum\limits_{x\in \mathbb{S}}\psi(tr(xA^{T})).$$
	\vskip 0.5 cm
	\begin{lem}\label{2.1} Let $A,B\in M_{m\times n}$ and ${\rm rank}(A)={\rm rank}(B).$ Then we have
		$$G_{m\times n}(M_{m\times n,u},A)=G_{m\times n}(M_{m\times n,u},B).$$
	\end{lem}
	\bpf
	Since ${\rm rank}(A)={\rm rank}(B),$ there exist $P\in {\rm GL}_m(\mathbb{F}_q)$ and $Q\in {\rm GL}_n(\mathbb{F}_q)$ such that $A=PBQ.$ Then we have
	\begin{align*}
		G_{m\times n}(M_{m\times n,u},A)&=\sum\limits_{x\in M_{m\times n,u}}\psi(tr(x(PBQ)^T))\\
		&=\sum\limits_{x\in M_{m\times n,u}}\psi(tr(xQ^TB^TP^T))\\
		&=\sum\limits_{x\in M_{m\times n,u}}\psi(tr(P^TxQ^TB^T))\\
		&=\sum\limits_{y\in M_{m\times n,u}}\psi(tr(yB^T))\\
		&=G_{m\times n}(M_{m\times n,u},B).
	\end{align*}
	\qed
	\epf
	\vskip 0.5 cm
	Next, we introduce the Gauss sums over square matrices. For any matrices $A,B\in M_n,$ we denote by $A\sim B$ if $A$ is similar to $B,$ i.e., there exists  $P\in{\rm GL}_n(\mathbb{F}_q)$  such that $P^{-1}AP=B.$ For any $A\in M_n,$ define 
	$$\left[A\right]:=\left\{B\in M_n\,\big{|}\,B\sim A,\right\}.$$
	For any $e\in\mathbb{N}^*$ and $A,B\in M_n,$ set
	$$G_{e}(\mathbb{U},A):=\sum\limits_{x\in \mathbb{U}}\psi(tr(x^eA)),\ G_{e}(A,B):=G_{e}(\left[A\right],B).$$ Similar to the proof of Lemma \ref{2.1}, we have
	\vskip 0.5 cm

	\begin{lem}\label{2.2}
		Let $M_n=\coprod\limits_{i=1}^{t}\left[A_i\right]$ and $\mathbb{U}=\coprod\limits_{j=1}^{t'}\left[A_j\right],$ where $A_1,A_2,\dots,A_t\in M_n,$ $1\leqslant t'\leqslant t,$ and $[A_i]\cap [A_j]=\emptyset$ for all $1\leqslant i\neq j\leqslant t.$ Let $A,B\in M_n.$ If $A\sim B,$ then
		$$G_{e}(\mathbb{U},A)=G_{e}(\mathbb{U},B).$$
		In particular, since every matrix is similar to its transpose, we have
		$$G_{n\times n}(\mathbb{U},A)=\sum_{x\in\mathbb{U}}\psi({\rm tr}(xA^T))=G_1(\mathbb{U},A^T)=G_1(\mathbb{U},A).$$
		
	\end{lem}
	
	\vskip 0.5 cm
	
	For any $\alpha\in \mathbb{F}_q,$ $0\leqslant u,r\leqslant m,$ we also define 
	$$Y_{m\times n,u,r}^{\alpha}:=\left\{ A\,\Big{|}\, A=(a_{ij}) \in M_{m\times n,u},a_{11}+a_{22}+\cdots+a_{rr}=\alpha
	\right\}$$ 
	and
	$$g_{m\times n,u,r}=\sharp Y_{m\times n,u,r}^{0}-\sharp Y_{m\times n,u,r}^{1}. $$
	Then we have
	\vskip 0.5 cm
	\begin{lem}\label{2.3}
		Let $r\in\{0,1,2,\ldots, m\}$ and  $A\in M_{m\times n,r}.$ Then we have 
		$$G_{m\times n}(M_{m\times n,u},A)=g_{m\times n,u,r}.$$ 
	\end{lem}
	\bpf
	By Lemma \ref{2.1}, w.l.o.g., we may assume $A=(a_{ij})_{m\times n}$ with $a_{11}=a_{22}=\dots=a_{rr}=1$ and $a_{ij}=0$ otherwise. Note that 
	$$\sharp Y_{m\times n,u,r}^{1}=\sharp Y_{m\times n,u,r}^{\alpha},\ \ \ \text{for all }\,\alpha\in \mathbb{F}_q^*.$$
	Then we have
	\begin{align*}
		G_{m\times n}(M_{m\times n,u},A)&=\sum\limits_{x\in M_{m\times n,u}}\psi(tr(xA^T))\\
		&=\sum\limits_{\alpha\in F_q}\sharp Y_{m\times n,u,r}^{\alpha}\cdot\psi(\alpha)\\
		&=\sharp Y_{m\times n,u,r}^{0}+\sum\limits_{\alpha\in \mathbb{F}_q^*}\sharp Y_{m\times n,u,r}^{\alpha}\cdot\psi(\alpha)\\
		&=\sharp Y_{m\times n,u,r}^{0}+\sharp Y_{m\times n,u,r}^{1}\sum\limits_{\alpha\in \mathbb{F}_q^*}\psi(\alpha)\\
		&=\sharp Y_{m\times n,u,r}^{0}-\sharp Y_{m\times n,u,r}^{1}\\
		&=g_{m\times n,u,r}.
	\end{align*}\qed
	\epf
	\vskip 0.5 cm
	
	The number $g_{m\times n,u,r}$ has been studied in the coding theory community. The approach of Delsarte {\rm\cite{PD}} realized 
	$g_{m\times n,u,r}$
	as the eigenvalues of a certain association scheme on $M_{m\times n}$ with rank as metric. We have
	\vskip 0.5 cm
	\begin{thm}{\rm ({\rm\cite{PD}} Theorem~A2)}\label{2.4}
		Let $0\leqslant u,r\leqslant m.$ Then we have
		$$
		g_{m\times n,u,r}=\sum\limits_{i=0}^{m}(-1)^{u-i}q^{in+\binom{u-i}{2}}\binom{m-i}{m-u}_q\binom{m-r}{i}_q.
		$$
	\end{thm}
	\vskip 0.5 cm
	
	In 2016, Ravagnani~{\rm\cite{AR}} gave another proof of Theorem~\ref{2.4} as an application of the MacWilliams identities for Delsarte rank-metric codes. In 2020, Beelen and Ghorpade~{\rm\cite{PB}}, while studying codes associated with determinantal varieties, obtained the following formula
	$$
	g_{m\times n,u,r}=\sum\limits_{i=0}^{r}(-1)^iq^{\binom{i}{2}+i(m-r)}\binom{u}{i}_q\binom{m-r}{u-i}_q\prod_{t=0}^{u-i-1}(q^{n-i}-q^t).
	$$
	In 2025, by using the technique of generating functions, Balasubramanian, Kaipa and Khurana~\rm\cite{KKH} also gave a formula:
	$$
	g_{m\times n,u,r}=\sum\limits_{i=0}^{u}(-1)^{i}\binom{r}{i}_qq^{\binom{i}{2}+r(u-i)}\sharp M_{(m-r)\times(n-r),u-i}.
	$$

	\vskip 0.5 cm

	Next, we introduce the Fourier transform. Let $H$ be a finite abelian group, and let
	$\widehat{H}:=\text{Hom}_{\mathbb{Z}}(H,\mathbb{C}^*)$
	be the character group of $H.$ Clearly,
	$H\cong\widehat{H}.$
	For any function $f:H\rightarrow \mathbb{C},$  the function
	$$\widehat{f}:\widehat{H}\rightarrow\mathbb{C},\
	\chi\mapsto\sum\limits_{x\in H}f(x)\chi(x),$$
	is called the Fourier transform of $f.$ The Fourier transform can be inverted.
	
	\vskip 0.5 cm
	\begin{thm}\label{2.6} \rm({\rm\cite{AS}})
		Let $\widehat{f}$ be the Fourier transform of $f: H\rightarrow\mathbb{C}.$ Then we have
		$$    f=\frac{1}{\sharp H}\sum\limits_{\chi\in\widehat{H}}\widehat{f}(\overline{\chi})\chi. $$
	\end{thm}
	\vskip 0.5 cm
	
	Next we consider the additive character group of $M_{m\times n}.$ Let $\psi$ be the canonical additive character of $\mathbb{F}_q.$
	Then the map
	$$
	\left\langle\_,\_\right\rangle:M_{m\times n}\times M_{m\times n}\rightarrow{\mathbb{F}_q}\rightarrow\mathbb{C}^*,
	(x_1,x_2)\mapsto {\rm tr}(x_1x_2^T)\mapsto\psi({\rm tr}(x_1x_2^T))$$
	is a non-degenerate symmetric bilinear map. Hence, we have
	\vskip 0.5 cm
	
	\begin{lem}\label{2.7}
		$\left\langle\_,\_\right\rangle$ induces an group isomorphism:
		$$
		\rho:M_{m\times n}\rightarrow\widehat{M_{m\times n}},\ 
		y\mapsto\chi_y:=\left\langle\_,y \right\rangle.$$
	\end{lem}
	\vskip 0.5 cm
	
	For any non-trivial additive character $\psi,$ we define the Gauss sum
	$$G(\eta,\psi):=\sum\limits_{c\in\mathbb{F}_q^*}\psi(c)\eta(c).$$
	In this paper, for a fixed finite field $\mathbb{F}_q$ with $q$ odd, we define 
	$G:=G(\eta,\psi)$
	where $\psi$ is the canonical additive character of $\mathbb{F}_q.$ At the end of this section, we recall some results of character sums over finite fields which will be used in the following sections.
	\vskip 0.5 cm
	\begin{thm}{\rm({\rm\cite{LN}} \text{Theorem~5.15})}\label{2.8}
		Let $\mathbb{F}_q$ be a finite field with $q=p^s,$ where $p$ is an odd prime and $s\in\mathbb{N}^*.$ Then
		$$G=
		\left\{\begin{array}{ll}(-1)^{s-1}q^{\frac{1}{2}}, &\text{if}\  p\equiv1\pmod{4},\\[10pt]
			(-1)^{s-1}{\rm i}^sq^{\frac{1}{2}},&\text{if}\  p\equiv3\pmod{4}.\end{array}
		\right.
		$$ 
	\end{thm}
	\vskip 0.5 cm

	\begin{thm}{\rm({\rm\cite{LN}} \text{Theorem~5.33})}\label{2.9}
		Let $\psi$ be a nontrivial additive character of $\mathbb{F}_q$ with $q$ odd, and let $f(x)=a_2x^2+a_1x+a_0\in \mathbb{F}_q\left[x\right]$ with $a_2\neq0.$ Then
		$$\sum\limits_{c\in\mathbb{F}_q }\psi(f(c))=
		\psi(a_0-a_1^2(4a_2)^{-1})\eta(a_2)G.
		$$ 
	\end{thm}

	\vskip 0.5 cm

	\begin{thm} {\rm({\rm\cite{LN}} \text{Theorem~5.48})}\label{2.10}
		Let $f(x)=a_2x^2+a_1x+a_0\in \mathbb{F}_q\left[x\right]$ with $q$ odd and $a_2\neq0.$ Let $\Delta(f)=a_1^2-4a_2a_0$ be the determinant of $f(x).$ Then we have
		$$\sum\limits_{c\in \mathbb{F}_q}\eta(f(c))=
		\left\{\begin{array}{ll}-\eta(a_2), &\text{if}\  \Delta(f)\neq0,\\[10pt]
			(q-1)\eta(a_2),&\text{if}\  \Delta(f)=0.\end{array}
		\right.
		$$ 
	\end{thm}
	\vskip 0.5 cm

	\section{ Proof of Theorem~1.1}\label{s3}
	Let $S$ be a finite set and $M$ be an abelian group.
	For any map $f: S\rightarrow M$ and $x\in M,$ the fiber counting function $P_f(x)$ is defined as
	\begin{equation}P_f(x):=\frac{\sharp f^{-1}(x)}{\sharp S},\label{e3.1}\end{equation}
	where $f^{-1}(x)$ is the preimage of $x.$ Let $\widehat{M}:=\text{Hom}_{\mathbb{Z}}(M,\mathbb{C}^*)$ be the additive character group of $M.$
	For all $\chi\in\widehat{M},$ we have
	\begin{equation}\label{e3.2}\widehat{P}_f(\chi)=\sum\limits_{x\in M}P_{f}(x){\chi(x)}=\frac{1}{\sharp S}\sum\limits_{s\in S}{\chi(f(s))},\;\chi\in \widehat{M}.\end{equation}
	
	Let $\phi:M_{m\times n, u}\rightarrow M_{m\times n}$
	be the inclusion map and
	\begin{align*}
		\varphi:M_{m\times n, u}^k&\rightarrow  M_{m\times n},\\
		(x_1,x_2,\dots,x_k)&\mapsto x_1+x_2+\cdots+x_k.
	\end{align*}
	Then we have
	\begin{equation}\label{e3.3}
		N _{1,k}(M_{m\times n};M_{m\times n,u},A)=\sharp\varphi^{-1}(A)\xlongequal{\eqref{e3.1}}(\sharp M_{m\times n,u})^k\cdot P_{\varphi}(A),\ \ \ \forall \;A\in M_{m\times n}.
	\end{equation}
	By equation \eqref{e3.2}, for all $\chi\in\widehat{M_{m\times n}},$ we have
	\begin{equation}
		\begin{aligned}
			\widehat{P}_{\varphi}({\chi})&=\frac{1}{(\sharp M_{m\times n,u})^k}\sum\limits_{(x_1,x_2,\dots,x_k)\in M_{m\times n, u}^k}{\chi(x_1+x_2+\cdots+x_k)}\\
			&=\frac{1}{(\sharp M_{m\times n,u})^k}\sum\limits_{(x_1,x_2,\dots,x_k)\in M_{m\times n, u}^k}{\chi(x_1)}{\chi(x_2)}\cdots{\chi(x_k)}\\
			&=\left(\frac{1}{\sharp 
				M_{m\times n,u}}\sum\limits_{x_1\in M_{m\times n, u}}{\chi\left(x_1\right)}\right)^k \\
			&=\widehat{P}_{\phi}({\chi})^k.\label{e3.5}
		\end{aligned}
	\end{equation}
	Using the notation of Lemma \ref{2.7}, for any $y\in M_{m\times n},$ we have
	\begin{equation}
		\begin{aligned}\label{e3.4}
			\widehat{P}_{\phi}(\overline{\chi_{y}})
			&=\frac{1}{\sharp M_{m\times n, u}}\sum\limits_{x\in M_{m\times n, u}}\overline{\chi_y}(x)\\
			&=\frac{1}{\sharp M_{m\times n, u}}\sum\limits_{x\in M_{m\times n, u}}\chi_y(-x)\\
			&=\frac{1}{\sharp M_{m\times n, u}}\sum\limits_{z\in M_{m\times n, u}}\chi_y(z)\\
			&=\frac{1}{\sharp M_{m\times n, u}}\sum\limits_{z\in M_{m\times n, u}}\psi({\rm tr}(zy^T))\\
			&=\frac{1}{\sharp M_{m\times n, u}}G_{m\times n}(M_{m\times n,u},y).
		\end{aligned}
	\end{equation}
	Then for any $A\in M_{m\times n,r},$ we have
	\begin{align*}
		N _{1,k}(M_{m\times n};M_{m\times n,u},A)
		&\xlongequal{\eqref{e3.3}}(\sharp M_{m\times n,u})^k\cdot P_{\varphi}(A)\\
		&\xlongequal{{\rm Theorem} \,\ref{2.6}}\frac{(\sharp M_{m\times n,u})^k}{\sharp M_{m\times n}}\cdot \sum\limits_{\chi\in \widehat{M_{m\times n}}}\widehat{P}_{\phi}(\overline{\chi})\chi(A)\\
		&\xlongequal{{\rm Lemma} \,\ref{2.7}}\frac{(\sharp M_{m\times n,u})^k}{\sharp M_{m\times n}}\cdot \sum\limits_{y\in{M_{m\times n}}}\widehat{P}_{\varphi}(\overline{\chi_y})\chi_y(A)\\
		&\xlongequal{\eqref{e3.5}}\frac{(\sharp M_{m\times n,u})^k}{\sharp M_{m\times n}}\cdot \sum\limits_{y\in{M_{m\times n}}}\widehat{P}_{\phi}(\overline{\chi_y})^k\chi_y(A)\\
		&\xlongequal{\eqref{e3.4}}\frac{(\sharp M_{m\times n,u})^k}{\sharp M_{m\times n}}\cdot \sum\limits_{y\in{M_{m\times n}}}(\frac{1}{\sharp M_{m\times n, u}}G_{m\times n}(M_{m\times n,u},y))^k\chi_y(A)\\
		&=\frac{1}{\sharp M_{m\times n}}\cdot\sum\limits_{i=0}^{m}\sum\limits_{y\in M_{m\times n,i}}(G_{m\times n}(M_{m\times n,u},y))^k\chi_y(A)\\
		&\xlongequal{{\rm Lemma} \,\ref{2.3}}\frac{1}{{q^{mn}}}\cdot\sum\limits_{i=0}^{m}(g_{m\times n,u,i})^k\sum\limits_{y\in M_{m\times n,i}}\chi_y(A)\\
		&\xlongequal{{\rm Lemma} \,\ref{2.3}}\frac{1}{q^{mn}}\cdot\sum\limits_{i=0}^{m}(g_{m\times n,u,i})^k\cdot g_{m\times n,i,r}.\\
	\end{align*}
	Then, by Theorem~\ref{2.4}, we have
	\begin{align*}
		N _{1,k}(M_{m\times n};M_{m\times n,u},A)&=\frac{1}{q^{mn}}\sum\limits_{i=0}^{m}\left(\sum\limits_{j=0}^{m}(-1)^{u-j}q^{jn+\binom{u-j}{2}}\binom{m-j}{m-u}_q\binom{m-i}{j}_q\right)^k\\
		&\;\;\;\;\;\;\;\;\;\;\;\;\;\;\;\;\cdot \left(\sum\limits_{l=0}^{m}(-1)^{i-l}q^{ln+\binom{i-l}{2}}\binom{m-l}{m-i}_q\binom{m-r}{l}_q\right).
	\end{align*}\qed

	\vskip 0.5 cm

	\section{ The case of square matrices}\label{s4}
	We introduce a lemma which will be used in the next section:
	\begin{lem}\label{4.1}
		Let $M_n=\coprod\limits_{i=1}^{t}\left[A_i\right]$ and $\mathbb{U}=\coprod\limits_{j=1}^{t'}\left[A_j\right],$ where $A_1,A_2,\dots,A_t\in M_n,$ $1\leq t'\leq t,$ and $[A_i]\cap [A_j]=\emptyset,$ for all $1\leq i\neq j\leq t.$  Then, for any $A\in M_n,$  we have 
		$$N_{e,k}(M_n;\mathbb{U},A)=\frac{1}{q^{n^2}}\cdot\sum\limits_{i=1}^{t}\left(\sum\limits_{j=1}^{t'}G_{e}\left(A_j,A_i\right)\right)^k G_{1}(A_i,-A).$$
	\end{lem}
	
	\bpf
	Similar to the proof of Theorem~\ref{1.1}, define
	$$
	\phi_e:\mathbb{U}\rightarrow M_{n},\ x\mapsto x^e,
	$$
	and
	$$\varphi_e:\mathbb{U}^k\rightarrow  M_{ n},\ \ 
	(x_1,x_2,\dots,x_k)\mapsto x_1^e+x_2^e+\cdots+x_k^e.$$
	For all $A,y\in M_n,$  we have 
	\begin{equation}\label{e4.1}
		N _{e,k}(M_{n};\mathbb{U},A)=(\sharp \mathbb{U})^k\cdot P_{\varphi_e}(A),
	\end{equation}
	\begin{equation}\label{e4.2}
		P_{\varphi_e}(A)=\frac{1}{\sharp M_{n}}\cdot\sum\limits_{\chi\in \widehat{M_{n}}}\widehat{P}_{\varphi_e}(\overline{\chi})\chi(A),
	\end{equation}
	\begin{equation}\label{e4.3}\widehat{P}_{\varphi_e}(\chi_y)=(\widehat{P}_{\phi_e}(\chi_y))^k,\end{equation}
	\begin{equation}\label{e4.4}
		\widehat{P}_{\phi_e}({\chi_y})=\frac{1}{\sharp\mathbb{U}}\sum\limits_{x\in\mathbb{U}}{\chi_y}(\phi_e(x))=\frac{1}{\sharp\mathbb{U}}\sum\limits_{x\in\mathbb{U}}\psi({\rm tr}(x^ey^T))\xlongequal{{\rm Lemma}\ \ref{2.2}}\frac{1}{\sharp\mathbb{U}}G_{e}(\mathbb{U},y).
	\end{equation}
	Hence, we obtain that
	\begin{align*}
		N _{e,k}(M_{n};\mathbb{U},A)
		&\xlongequal{\eqref{e4.1}}(\sharp \mathbb{U})^k\cdot P_{\varphi_e}(A)\\
		&\xlongequal{\eqref{e4.2}}\frac{(\sharp\mathbb{U})^k}{\sharp M_{n}}\cdot \sum\limits_{\chi\in \widehat{M_{n}}}\widehat{P}_{\varphi_e}(\overline{\chi})\chi(A)\\
		&=\frac{(\sharp\mathbb{U})^k}{\sharp M_{n}}\cdot \sum\limits_{\chi\in \widehat{M_{n}}}\widehat{P}_{\varphi_e}(\chi)\overline{\chi}(A)\\
		&\xlongequal{{\rm Lemma}\ \ref{2.7}}\frac{(\sharp\mathbb{U})^k}{\sharp M_{n}}\cdot \sum\limits_{y\in{M_{n}}}\widehat{P}_{\varphi_e}(\chi_y)\overline{\chi_y}(A)\\
		&\xlongequal{\eqref{e4.3}}\frac{(\sharp\mathbb{U})^k}{\sharp M_{n}}\cdot \sum\limits_{y\in{M_{n}}}\widehat{P}_{\phi_e}(\chi_y)^k\overline{\chi_y}(A)\\
		&=\frac{(\sharp\mathbb{U})^k}{\sharp M_{n}}\cdot \sum\limits_{i=1}^{t}\sum\limits_{y\in{\left[A_i\right]}}\widehat{P}_{\phi_e}(\chi_y)^k\psi(-{\rm tr}(Ay^T))\\
		&\xlongequal{\eqref{e4.4}}\frac{(\sharp\mathbb{U})^k}{\sharp M_{n}}\cdot \sum\limits_{i=1}^{t}\sum\limits_{y\in{\left[A_i\right]}}\left(\frac{1}{\sharp\mathbb{U}}G_{e}(\mathbb{U},y)\right)^k\psi(-{\rm tr}(Ay^T))\\
		&\xlongequal{{\rm Lemma}\  \ref{2.2}}\frac{1}{\sharp M_{n}}\cdot \sum\limits_{i=1}^{t}G_{e}(\mathbb{U},A_i)^k\sum\limits_{y\in{\left[A_i\right]}}\psi(-{\rm tr}(Ay^T))\\
		&\xlongequal{{\rm Lemma}\  \ref{2.2}}\frac{1}{\sharp M_{n}}\cdot \sum\limits_{i=1}^{t}G_{e}(\mathbb{U},A_i)^k\sum\limits_{z\in{\left[A_i\right]}}\psi(-{\rm tr}(zA))\\
		&=\frac{1}{q^{n^2}}\cdot\sum\limits_{i=1}^{t}\left(\sum\limits_{j=1}^{t'}G_{e}(A_j,A_i)\right)^k G_{1}(A_i,-A).
	\end{align*}\qed
	\epf

	\vskip 0.5 cm

	\section{Proof of Theorem~\ref{1.3}}\label{s5}
	For $ M_2,$ it is well known that there are the following four types of similarity classes:
	\begin{itemize}\itemsep=2ex
		\item[\rm(I)]  $\lambda I=\begin{bmatrix}
			\lambda &0\\
			0&\lambda 
		\end{bmatrix},$ $\lambda \in\mathbb{F}_q,$  and $\sharp\left[\lambda I\right]=1,$ where $I=\begin{bmatrix}
			1 &0\\
			0&1
		\end{bmatrix}.$
		\item[\rm(II)] $ J(a,d):=\begin{bmatrix}
			a &0\\
			0&d 
		\end{bmatrix},$ $a\neq d \in\mathbb{F}_q,$ and $\sharp\left[J(a,d)\right]=q(q+1).$
		\item[\rm(III)] $ J(b):=\begin{bmatrix}
			b&1\\
			0&b 
		\end{bmatrix},$ $b \in\mathbb{F}_q,$  and $\sharp\left[J(b)\right]=(q-1)(q+1).$
		
		\item[\rm(IV)] $K(a_0,a_1):=\begin{bmatrix}
			0&-a_0\\
			1&-a_1 
		\end{bmatrix},$  where the characteristic polynomial $t^2+a_1t+a_0$ of $K(a_0,a_1)$  is irreducible over $\mathbb{F}_q,$ and $\sharp\left[K(a_0,a_1)\right]=q(q-1).$ 
	\end{itemize}
	By Lemma \ref{4.1}, we have
	$$N _{2,k}(M_2;M_2,O)=\frac{1}{\sharp M_{2}}\cdot\sum\limits_{y\in M_2}G_{2}(M_2,y)^k \psi\left({\rm tr}\left(-yO\right)\right)=\frac{1}{\sharp M_{2}}\cdot\sum\limits_{y\in M_2}G_{2}(M_2,y)^k.$$
	This sum is computed by classifying $y$ according to its rational canonical form.
	
	First, assuming $y=O,$  we have  
	\begin{equation}\label{eG1}
		G_{2}(M_2,O)=\sum\limits_{x\in M_2}\psi\left(tr\left(x^2O\right)\right)=\sharp M_2=q^4.
	\end{equation}
	
	Second, assume $y=\lambda I$ with $\lambda\in\mathbb{F}_q^*.$  
	Let $x=\begin{bmatrix}
		e&f\\
		g&h
	\end{bmatrix}\in M_2.$ Then the number of pairs $(f,g)$ such that $fg=0$ is $2q-1$ and the number of pairs such that $fg=c$ is $q-1$ for any $c\in \mathbb{F}_q^*.$ Hence, for any $\lambda\in \mathbb{F}_q^*,$ by Theorem~\ref{2.9}, we have
	\begin{align*}
		G_{2}(M_2,\lambda I)&=\sum\limits_{x\in M_2}\psi\left({\rm tr}\left(\begin{bmatrix}
			e&f\\
			g&h
		\end{bmatrix}^2\lambda I\right)\right)\\[10pt]
		&=\sum\limits_{e,f,g,h\in \mathbb{F}_q}\psi\left(\lambda(e^2+h^2+2fg)\right)\\
		&=(2q-1)\sum\limits_{e,h\in \mathbb{F}_q}\psi\left(\lambda(e^2+h^2)\right)+(q-1)\sum\limits_{c\in \mathbb{F}_q^*}\sum\limits_{e,h\in \mathbb{F}_q}\psi\left(\lambda(e^2+h^2+c)\right)\\
		&=(2q-1)\left(\sum\limits_{e\in \mathbb{F}_q}\psi\left(\lambda e^2\right)\cdot\sum\limits_{h\in \mathbb{F}_q}\psi\left(\lambda h^2\right)\right)\\[10pt]
		&\ +(q-1)\sum\limits_{e\in \mathbb{F}_q}\psi\left(\lambda e^2\right)\cdot\sum\limits_{h\in \mathbb{F}_q}\psi\left(\lambda h^2\right)\cdot\sum\limits_{c\in \mathbb{F}_q^*}\psi(\lambda c)\\
		&=(2q-1)\left(\eta(\lambda)^2G^2\right)+(q-1) \eta(\lambda)^2G^2\sum\limits_{c\in \mathbb{F}_q^*}\psi(\lambda c)\\
		&=qG^2.
	\end{align*}
	By Theorem~\ref{2.8}, we have
	\begin{equation}\label{e6.0}G^2=
		\left\{\begin{array}{ll}q, &\text{if}\  q\equiv1\pmod{4},\\[10pt]
			-q,&\text{if}\  q\equiv3\pmod{4},\end{array}
		\right.
		\ 
		\text{i.e.},\ G^2=\eta\left(-1\right)q.\end{equation}
	So we have
	\begin{equation}\label{eG2}
		G_{2}(M_2,\lambda I)=\eta(-1)q^2
	\end{equation}
	and
	\begin{equation}\label{e5.1}
		\sum\limits_{\lambda\in\mathbb{F}_q}G_{2}(M_2,\lambda I)^k=q^{4k}+(q-1)q^kG^{2k}=q^{4k}+\eta\left(-1\right)^k(q-1)q^{2k}.
	\end{equation}

	Finally, we consider  $y\neq \lambda I, \lambda\in\mathbb{F}_q.$  Let $t^2+a_1 t+a_0\in\mathbb{F}_q[t]$ \medskip be the characteristic polynomial of $y.$  Then the Frobenius normal form of $y$ is $L(a_0,a_1):=\begin{bmatrix}
		0&-a_0\\
		1&-a_1 
	\end{bmatrix}.$ Hence, we have
	\begin{align*}
		G_{2}(M_2,y)&=G_{2}(M_2,L(a_0,a_1))\\
		&=\sum\limits_{e,f,g,h\in \mathbb{F}_q}\psi\left({\rm tr}\left(\begin{bmatrix}
			e^2+fg&ef+fh\\
			eg+hg&h^2+fg
		\end{bmatrix}\begin{bmatrix}
			0&-a_0\\
			1&-a_1 
		\end{bmatrix}\right)\right)\\
		&=\sum\limits_{e,f,g,h\in \mathbb{F}_q}\psi\left(ef+fh-a_0\left(eg+hg\right)-a_1\left(h^2+fg\right)\right)\\
		&=\sum\limits_{e,f,g,h\in \mathbb{F}_q}\psi\left(\left(e+h-a_1g\right)f-a_0\left(eg+hg\right)-a_1h^2\right).
	\end{align*}
	If $e,h,g\in\mathbb{F}_q$ are fixed and  $e+h-a_1g\neq0,$ then we have 
	$$\sum\limits_{f\in \mathbb{F}_q}\psi\left(\left(e+h-a_1g\right)f-a_0\left(eg+hg\right)-a_1h^2\right)=0.$$
	So we obtain that 
	\begin{equation}\label{e6.1-1}
		G_{2}(M_2, y)=\!\!\!\sum\limits_{e,f,g,h\in\mathbb{F}_q, \atop e+h=a_1g}\psi\left(-a_0g\left(e+h\right)-a_1h^2\right)\!=q\!\!\sum\limits_{e,g,h\in\mathbb{F}_q, \atop e+h=a_1g}\psi\left(-a_0a_1g^2-a_1h^2\right).
	\end{equation}
	
	{\bf Case} (1) Assume  $a_1=0.$ Then $e+h=a_1g=0$ for all $g\in\mathbb{F}_q,$ and so 
	\begin{equation}\label{eG3}
		G_{2}(M_2, y)=q\sum\limits_{e,g,h\in\mathbb{F}_q}\sum\limits_{e+h=0}\psi(0)=q^3.
	\end{equation}
	Since $$L(a_0,0)\sim\left\{\begin{array}{ll}J(0),&\text{if}\ a_0=0,\\
		J(a,d),&\text{if}\ \eta(-a_0)=1,\\
		K(a_0,0),&\text{if}\ \eta(-a_0)=-1,
	\end{array}
	\right.$$ by \eqref{eG3}, we have
	\begin{equation}\label{e5.2}
		\begin{aligned}
			&\sum\limits_{a_0\in\mathbb{F}_q}\sum\limits_{y\in M_2\atop y\sim L(a_0,0)}G_2(M_2,y)^k\\
			&=(q-1)(q+1)q^{3k}+\frac{q-1}{2}\cdot q(q+1)\cdot q^{3k}+\frac{q-1}{2}\cdot q(q-1)\cdot q^{3k}\\
			&=(q^3-1)q^{3k}.
		\end{aligned}
	\end{equation}

	{\bf Case} (2) Assume $a_1\neq0$ and $a_0=0.$ 
	By \eqref{e6.1-1} we have
	\begin{equation}\label{eG4}
		G_{2}(M_2, y)=q^2\sum\limits_{h\in\mathbb{F}_q}\psi(-a_1h^2)=q^2\eta(-a_1)G.
	\end{equation}
	
	Notice that  $L(0,a_1)\sim J(0,-a_1),$ we have
	\begin{equation}\label{e5.3}
		\begin{aligned}
			\sum\limits_{a_1\in\mathbb{F}_q^*}\sum\limits_{y\in M_2\atop y\sim J(0,-a_1)}G_2(M_2,y)^k
			&\xlongequal[]{\eqref{eG4}}\sum\limits_{a_1\in\mathbb{F}_q^*}\sum\limits_{y\in M_2\atop y\sim J(0,-a_1)}\left(q^2\eta(-a_1)G\right)^k\\
			&=q^{2k+1}(q+1)G^k\sum\limits_{a_1\in\mathbb{F}_q^*}\eta(-a_1)^k\\
			&\xlongequal[]{\eqref{e6.0}}\left\{\begin{array}{ll}0, &\text{if}\  k\ {\rm is\  odd},\\[10pt]
				q^{2k+\frac{k}{2}+1}(q^2-1)\eta(-1)^{\frac{k}{2}},&\text{if}\  k\ {\rm is\  even}.\end{array}
			\right.
		\end{aligned}
	\end{equation}

	{\bf Case} (3) Assume $a_1\neq0$ and $a_0\neq0$. By \eqref{e6.1-1}, we have
	\begin{align*}
		G_2(M_2,y)&=q\sum_{c,h\in\mathbb{F}_q}\psi\left(-\frac{a_0}{a_1}c^2-a_1h^2\right)\\
		&=q\left(\sum_{c\in\mathbb{F}_q}\psi\left(-\frac{a_0}{a_1}c^2\right)\right)\left(\sum_{h\in\mathbb{F}_q}\psi(-a_1h^2)\right)\\
		&=q\cdot\eta\left(-\frac{a_0}{a_1}\right)G\cdot\eta(-a_1)G\\
		&=q\eta(a_0)G^2.
	\end{align*}
	By \eqref{e6.0}, $G^2=\eta(-1)q$, and so
	\begin{equation}
	\label{eG5}
	G_2(M_2,y)=q\eta(a_0)\cdot\eta(-1)q=\eta(-1)q^2\eta(a_0).\end{equation}
	Hence
	$$
		G_2(M_2,y)^k=\eta(-1)^k q^{2k}\eta(a_0)^k.
	$$
	
	For a fixed $a_0\in\mathbb{F}_q^*$, define
	$$\begin{array}{l}
		r_1(a_0):=\sum\limits_{a_1\in\mathbb{F}_q^*\atop \eta(a_1^2-4a_0)=1}1,\\[6pt]
		r_0(a_0):=\sum\limits_{a_1\in\mathbb{F}_q^*\atop \eta(a_1^2-4a_0)=0}1,\\[6pt]
		r_{-1}(a_0):=\sum\limits_{a_1\in\mathbb{F}_q^*\atop \eta(a_1^2-4a_0)=-1}1.
	\end{array}$$
	Clearly, $r_1(a_0)+r_0(a_0)+r_{-1}(a_0)=q-1$.
	
	The weighted sum over similarity classes (using class sizes $q(q+1)$, $(q-1)(q+1)$, $q(q-1)$ as before) gives
	\begin{align*}
		&\sum_{a_0\in\mathbb{F}_q^*}\sum_{y\sim L(a_0,a_1)\atop a_1\in \mathbb{F}_q^*}G_2(M_2,y)^k\cdot 1\\
		=&\eta(-1)^k q^{2k}\sum_{a_0\in\mathbb{F}_q^*}\eta(a_0)^k\left(q\left(q+1\right)r_1\left(a_0\right)+\left(q-1\right)\left(q+1\right)r_0\left(a_0\right)+q\left(q-1\right)r_{-1}\left(a_0\right)\right)\\
		=&\eta(-1)^k q^{2k}\sum_{a_0\in\mathbb{F}_q^*}\eta(a_0)^k\left(q^2\left(q-1\right)+q\,T\left(a_0\right)-r_0\left(a_0\right)\right)
	\end{align*}

	where
	$$T(a_0):=r_1(a_0)-r_{-1}(a_0)=\sum\limits_{a_1\in\mathbb{F}_q^*\atop \eta(a_1^2-4a_0)\neq0}\eta(a_1^2-4a_0)=\sum\limits_{a_1\in\mathbb{F}_q^*}\eta(a_1^2-4a_0).$$
	
	We evaluate $\sum_{a_0\in\mathbb{F}_q^*} \eta(a_0)^kq T(a_0)$ by Theorem~\ref{2.10}:
	\begin{align*}
		\sum_{a_0\in\mathbb{F}_q^*} \eta(a_0)^k T(a_0)
		&=q\sum_{a_0\neq0} \eta(a_0)^k \sum_{a_1\neq0} \eta(a_1^2-4a_0)\\
		&=q\sum_{a_1\neq0} \left( \sum_{a_0\neq0} \eta(a_0)^k \eta(a_1^2-4a_0) \right).
	\end{align*}

	{\bf (i)} $k$ is odd. Then $\eta(a_0)^k=\eta(a_0)$. By Theorem~\ref{2.10}, we have
	$$\sum_{a_0\neq0} \eta(a_0)\eta(a_1^2-4a_0)=\sum_{a_0\neq0}\eta(-4a_0^2+a_1^2a_0)=-\eta(-4)=-\eta(-1),$$
	and therefore
	\begin{equation}\label{6.3.1}\sum_{a_0\neq0} \eta(a_0)^kq T(a_0)=q\sum_{a_1\neq0}(-\eta(-1))=-q(q-1)\eta(-1).\end{equation}
	
	{\bf (ii)} $k$ is even. Then $\eta(a_0)^k=1$ for all $a_0\neq0.$ We have
	$$\sum_{a_0\neq0} \eta(a_1^2-4a_0)=-\eta(a_1^2)+\sum_{a_0\in \mathbb{F}_q} \eta(a_1^2-4a_0)=-1,$$
	and therefore
	\begin{equation}\label{6.3.2}\sum_{a_0\neq0} \eta(a_0)^kq T(a_0)=\sum_{a_1\neq0}(-1)=-q(q-1).\end{equation}

	Next we evaluate the remaining terms summed against $\eta(a_0)^k$.
	
	{\bf Term 1:} For $\displaystyle\sum_{a_0\neq0}\eta(a_0)^k q^2(q-1),$ we have
	\begin{equation}\label{6.3.3}\sum_{a_0\neq0}\eta(a_0)^k q^2(q-1) = q^2(q-1)\sum_{a_0\neq0}\eta(a_0)^k = \begin{cases} 0, & \text{if }k\text{ is odd}, \\ q^2(q-1)^2, &\text{if }k\text{ is even}. \end{cases}\end{equation}
	
	{\bf Term 2:} For $\displaystyle\sum_{a_0\neq0}-\eta(a_0)^k r_0(a_0)$, recall that $r_0(a_0)$ counts solutions to $a_1^2=4a_0$. When $\eta(a_0)=-1$, $r_0(a_0)=0$; when $\eta(a_0)=1$, $r_0(a_0)=2$. Hence
	\begin{equation}\label{6.3.4}\sum_{a_0\neq0}-\eta(a_0)^k r_0(a_0)=-\sum_{\eta(a_0)=1}\eta(a_0)^k\cdot 2 = -2\cdot\frac{q-1}{2}=-(q-1).\end{equation}

	By equation \eqref{6.3.1}, \eqref{6.3.2}, \eqref{6.3.3} and \eqref{6.3.4}, we obtain
	$$\sum_{a_0\neq0}\eta(a_0)^k\big(q^2(q-1)+q\,T(a_0)-r_0(a_0)\big)=\begin{cases}
		-(q-1)\left(1+q\eta\left(-1\right)\right), & \text{if }k\text{ is odd},\\[6pt]
		q^4-2q^3+1, & \text{if }k\text{ is even}.
	\end{cases}$$
	
	Multiplying by the prefactor $\eta(-1)^k q^{2k}$, the contribution of Case (3) is
	\begin{equation}\label{e5.4}\sum_{a_0,a_1\in\mathbb{F}_q^*}\sum_{y\in M_2\atop y\sim L(a_0,a_1)}G_2(M_2,y)^k=\begin{cases}
			-(q-1)(q+\eta(-1))q^{2k}, & \text{if }k\text{ is odd},\\[6pt]
			(q^4-2q^3+1)q^{2k}, & \text{if }k\text{ is even}.
	\end{cases}\end{equation}

	To summarize, by equations \eqref{e5.1}, \eqref{e5.2}, \eqref{e5.3} and \eqref{e5.4}, we have
	\begin{align*}
		&N _{2,k}(M_2;M_2,O)\\
		=&\frac{1}{\sharp M_{2}}\cdot\sum\limits_{y\in M_2}G_{2}(M_2,y)^{k}\\
		=&\frac{1}{q^4}\left(\sum\limits_{\substack{y= \lambda I,\atop \lambda\in\mathbb{F}_q}}+\sum\limits_{a_0\in\mathbb{F}_q}\sum\limits_{y\in M_2\atop y\sim L(a_0,0)}+\sum\limits_{a_1\in\mathbb{F}_q^*}\sum\limits_{y\in M_2\atop y\sim J(0,-a_1)}+\sum\limits_{a_0,a_1\in\mathbb{F}_q^*}\sum\limits_{y\in M_2\atop y\sim L(a_0,a_1)}\right)G_{2}(M_2,y)^k\\
		=&\left\{
		\begin{array}{ll}
			\frac{1}{q^4}\left(q^{4k}+q^{3k+3}-q^{3k}-q^{2k+2}+q^{2k+1}\right)
			,&\text{if}\ k\ \text{is\;odd,}\\[12pt]
			\frac{1}{q^4}\left(\begin{array}{l}q^{4k}+q^{3k+3}-q^{3k}+q^{2k+4}-2q^{2k+3}\\+q^{2k+1}+q^{2k+\frac{k}{2}+1}(q^2-1)\eta(-1)^{\frac{k}{2}}\end{array}\right)
			,&\text{if}\ k\ \text{is\;even.}\\
		\end{array}\right.
	\end{align*}

	\vskip 0.5 cm

	Next we consider $N _{2,k}(M_2;M_2,\mu I)$ for any $\mu\in \mathbb{F}_q^*.$  Similarly, we have 
	
	$$N _{2,k}(M_2;M_2,\mu I)=\frac{1}{\sharp M_{2}}\cdot\sum\limits_{y\in M_2}G_{2}(M_2,y)^k \psi\left({\rm tr}\left(-y \mu I\right)\right)=\frac{1}{\sharp M_{2}}\cdot\sum\limits_{y\in M_2}G_{2}(M_2,y)^k\psi\left({\rm tr}\left(-\mu y\right)\right).$$
	
	First, we treat the case $y=\lambda I$ with $\lambda\in\mathbb{F}_q$. By \eqref{eG1} and \eqref{eG2}, we have
	$$G_{2}(M_2,O)=q^4 \quad\text{and}\quad G_{2}(M_2,\lambda I)=\eta(-1)q^2 \ \text{for all }\lambda\in\mathbb{F}_q^*.$$
	Since ${\rm tr}(-\mu\lambda I)=-2\mu\lambda$, it follows that
	\begin{align*}
		\sum_{\lambda\in\mathbb{F}_q} G_{2}(M_2,\lambda I)^k \psi\big({\rm tr}(-\mu\lambda I)\big)
		&= G_{2}(M_2,O)^k\psi(0)+\sum_{\lambda\in\mathbb{F}_q^*} G_{2}(M_2,\lambda I)^k \psi(-2\mu\lambda)\\[6pt]
		&= q^{4k}+\big(\eta(-1)q^2\big)^k\sum_{\lambda\in\mathbb{F}_q^*}\psi(-2\mu\lambda)\\[6pt]
		&= q^{4k}+\eta(-1)^k q^{2k}\sum_{\lambda\in\mathbb{F}_q^*}\psi(-2\mu\lambda).
	\end{align*}
	For $\mu\in\mathbb{F}_q^*$ and $q$ is odd, we have $$\sum_{\lambda\in\mathbb{F}_q^*}\psi(-2\mu\lambda)=-1.$$
	Therefore,
	\begin{equation}\label{e5.5}
		\sum_{\lambda\in\mathbb{F}_q} G_{2}(M_2,\lambda I)^k \psi\big({\rm tr}(-\mu\lambda I)\big)=q^{4k}-\eta(-1)^k q^{2k}.
	\end{equation}

	Next we consider $y\neq \lambda I$. Let $t^2+a_1t+a_0$ be the characteristic polynomial of $y$, and let $L(a_0,a_1)$ be its Frobenius normal form as before. Notice that ${\rm tr}(y)=-a_1$, so the twist factor is $\psi(-\mu\,{\rm tr}(y))=\psi(\mu a_1)$.
	
	{\bf Case} (1) Assume $a_1=0$. Then ${\rm tr}(y)=0$ and $\psi(\mu a_1)=1$. By equation \eqref{eG3}, $G_2(M_2,y)=q^3$ for all such $y$. Hence the contribution is identical to the $A=O$ case (see equation \eqref{e5.2}):
	\begin{equation}\label{e5.6}
		\sum_{a_0\in\mathbb{F}_q}\sum_{y\sim L(a_0,0)}G_2(M_2,y)^k\psi(0)=(q^3-1)q^{3k}.
	\end{equation}
	
	{\bf Case} (2) Assume $a_1\neq0$ and $a_0=0$. By equation \eqref{eG4}, $G_2(M_2,y)=q^2\eta(-a_1)G$. The twist factor is $\psi(\mu a_1)$. Since $L(0,a_1)\sim J(0,-a_1)$ and each similarity class has size $q(q+1)$, we have
	\begin{align*}
		\sum\limits_{a_1\in\mathbb{F}_q^*}\sum\limits_{y\in M_2\atop y\sim J(0,-a_1)}G_2(M_2,y)^k\psi(\mu a_1)
		&=\sum_{a_1\in\mathbb{F}_q^*}q(q+1)\big(q^2\eta(-a_1)G\big)^k\psi(\mu a_1)\\[6pt]
		&=q^{2k+1}(q+1)G^k\sum_{a_1\in\mathbb{F}_q^*}\eta(-a_1)^k\psi(\mu a_1).
	\end{align*}
	We evaluate the character sum $S_k:=\sum_{a_1\in\mathbb{F}_q^*}\eta(-a_1)^k\psi(\mu a_1)$ according to the parity of $k$.
	
		If $k$ is odd, we have 
	$$\eta(-a_1)^k=\eta(-a_1)$$ 
	and 
	$$S_k=\sum_{a_1\in\mathbb{F}_q^*}\eta(-a_1)\psi(\mu a_1)=\eta(-\mu^{-1})\sum_{a_1\in\mathbb{F}_q^*}\eta(\mu a_1)\psi(\mu a_1)=\eta(-\mu)G.$$

	If $k$ is even, we have $$\eta(-a_1)^k=1$$ 
	and 
	$$S_k=\sum_{a_1\in\mathbb{F}_q^*}\psi(\mu a_1)=-1$$.

	Thus,
	\begin{equation}\label{e5.7}
		\sum\limits_{a_1\in\mathbb{F}_q^*}\sum\limits_{y\in M_2\atop y\sim J(0,-a_1)}G_2(M_2,y)^k\psi(\mu a_1)=
		\left\{\begin{array}{ll}
			\eta(-1)^{\frac{k+3}{2}}\eta(\mu)q^{\frac{5k+3}{2}}(q+1), &\text{if }k\text{ is odd},\\[6pt]
			-\eta(-1)^{\frac{k}{2}} q^{\frac{5k+2}{2}}(q+1), &\text{if }k\text{ is even}.
		\end{array}\right.
	\end{equation}

	{\bf Case} (3) Assume $a_1\neq0$ and $a_0\neq0$. By \eqref{eG5}, we have
	$$G_2(M_2,y)^k=\eta(-1)^kq^{2k}\eta(a_0)^k.$$
	
	Similarly, for a fixed $a_0\in\mathbb{F}_q^*$, define
	$$\begin{array}{l}
		S_1(a_0):=\sum\limits_{a_1\in\mathbb{F}_q^*\atop \eta(a_1^2-4a_0)=1}\psi(\mu a_1),\\[6pt]
		S_0(a_0):=\sum\limits_{a_1\in\mathbb{F}_q^*\atop \eta(a_1^2-4a_0)=0}\psi(\mu a_1),\\[6pt]
		S_{-1}(a_0):=\sum\limits_{a_1\in\mathbb{F}_q^*\atop \eta(a_1^2-4a_0)=-1}\psi(\mu a_1).
	\end{array}$$
	Since $\sum_{a_1\in\mathbb{F}_q}\psi(\mu a_1)=0$, we have $S_1(a_0)+S_0(a_0)+S_{-1}(a_0)=-1$.
	The weighted sum over similarity classes (using class sizes $q(q+1)$, $(q-1)(q+1)$, $q(q-1)$ from the $A=O$ case) gives
	\begin{align*}
		&\sum_{a_0\in\mathbb{F}_q^*}\sum_{y\sim L(a_0,a_1)\atop a_1\in\mathbb{F}_q^*}G_2(M_2,y)^k\psi(\mu a_1)\\
		=&\eta(-1)^k q^{2k}\sum_{a_0\in\mathbb{F}_q^*}\eta(a_0)^k\Big(q(q+1)S_1(a_0)+(q-1)(q+1)S_0(a_0)+q(q-1)S_{-1}(a_0)\Big).
	\end{align*}
	Using $S_1+S_0+S_{-1}=-1$, we have:
	\begin{equation}\label{e6.4-mu-1}
		q(q+1)S_1+(q-1)(q+1)S_0+q(q-1)S_{-1}=-q^2+q\,T(a_0)-S_0(a_0),
	\end{equation}
	where
	$$T(a_0):=S_1(a_0)-S_{-1}(a_0)=\sum\limits_{a_1\in\mathbb{F}_q^*\atop \eta(a_1^2-4a_0)\neq0}\eta(a_1^2-4a_0)\psi(\mu a_1)=\sum\limits_{a_1\in\mathbb{F}_q^*}\eta(a_1^2-4a_0)\psi(\mu a_1).$$
	
	We evaluate $\sum_{a_0\in\mathbb{F}_q^*} \eta(a_0)^k T(a_0)$ by exchanging the order of summation:
	\begin{align*}
		\sum_{a_0\in\mathbb{F}_q^*} \eta(a_0)^k T(a_0)
		&=\sum_{a_0\neq0} \eta(a_0)^k \sum_{a_1\neq0} \eta(a_1^2-4a_0)\psi(\mu a_1)\\
		&=\sum_{a_1\neq0} \psi(\mu a_1) \left( \sum_{a_0\neq0} \eta(a_0)^k \eta(a_1^2-4a_0) \right).
	\end{align*}
	
	We compute $f_k(a_1):= \sum_{a_0\neq0} \eta(a_0)^k \eta(a_1^2-4a_0) $ according to the parity of $k$.
	
	If $k$ is odd. Then $\eta(a_0)^k=\eta(a_0).$ By Theorem~\ref{2.10}, we have
	$$f_{k}(a_1)=\sum_{a_0\neq0} \eta(-4a_0^2+a_1^2a_0)=-\eta(0)+\sum_{a_0\in \mathbb{F}_q} \eta(-4a_0^2+a_1^2a_0)=-\eta(-4)=-\eta(-1).$$

	If $k$ is even. Then $\eta(a_0)^k=1$ for all $a_0\neq0.$ We have
	$$f_{k}(a_1)=\sum_{a_0\neq0} \eta(a_1^2-4a_0)=-\eta(a_1^2)+\sum_{a_0\in \mathbb{F}_q} \eta(a_1^2-4a_0)=-1$$
	and
	$$\sum_{a_0\neq0} \eta(a_0)^k T(a_0)=\sum_{a_1\neq0}\psi(\mu a_1)\cdot(-1)=-\sum_{a_1\neq0}\psi(\mu a_1)=1.$$

	Therefore,
	$$\sum_{a_0\neq0} \eta(a_0)^k T(a_0)=\sum_{a_1\neq0}\psi(\mu a_1)\cdot(-\eta(-1))=-\eta(-1)\sum_{a_1\neq0}\psi(\mu a_1)=\eta(-1).$$

	To summarize,
	\begin{equation}\label{eT-sum}
		\sum_{a_0\in\mathbb{F}_q^*} \eta(a_0)^k T(a_0)=
		\begin{cases}
			\eta(-1), & \text{if }k\text{ is odd},\\[6pt]
			1, & \text{if }k\text{ is even}.
		\end{cases}
	\end{equation}
	
	\medskip
	Next we evaluate the remaining two terms in \eqref{e6.4-mu-1} summed against $\eta(a_0)^k$.
	
	\medskip
	{\bf Term 1:} We have 
	$$\sum_{a_0\neq0}\eta(a_0)^k(-q^2) = -q^2\sum_{a_0\neq0}\eta(a_0)^k = \begin{cases} 0, & k \text{ odd}, \\ -q^2(q-1) = -q^3+q^2, & k \text{ even}. \end{cases}$$ 
	\medskip
	{\bf Term 2:} We consider $\displaystyle\sum_{a_0\neq0}\eta(a_0)^k S_0(a_0)$. Recall that 
	$$S_0(a_0)=\sum\limits_{a_1\in\mathbb{F}_q\atop a_1^2=4a_0}\psi(\mu a_1).$$ When $\eta(a_0)=-1$, the equation $a_1^2=4a_0$ has no solution in $\mathbb{F}_q$, so $S_0(a_0)=0$. When $\eta(a_0)=1$, there are exactly two solutions $a_1=\pm2\sqrt{a_0}$, so $S_0(a_0)=\psi(2\mu\sqrt{a_0})+\psi(-2\mu\sqrt{a_0})$. Therefore,
	$$\sum_{a_0\neq0}\eta(a_0)^k S_0(a_0)=\sum_{\eta(a_0)=1}\eta(a_0)^k\big(\psi(2\mu\sqrt{a_0})+\psi(-2\mu\sqrt{a_0})\big)=\sum_{c\in\mathbb{F}_q^*}\psi(2\mu c)=-1,$$
	where the last equality uses that $c=\sqrt{a_0}$ runs over $\mathbb{F}_q^*$ and $\psi(2\mu c)$ is a non-trivial additive character sum.
	
	\medskip
	Combining all three terms, we obtain
	$$\sum_{a_0\neq0}\eta(a_0)^k\big(-q^2+q\,T(a_0)-S_0(a_0)\big)=\begin{cases}\eta(-1)q+1, & \text{if }k\text{ is odd},\\[6pt] -q^3+q^2+q+1, & \text{if }k\text{ is even}.\end{cases}$$
	
	Multiplying by the prefactor $\eta(-1)^k q^{2k}$, the contribution of Case (3) is
	\begin{equation}\label{e5.8}
		\sum_{a_0,a_1\in\mathbb{F}_q^*}\sum_{y\in M_2\atop y\sim L(a_0,a_1)}G_2(M_2,y)^k\psi(\mu a_1)=\begin{cases}
			q^{2k+1}+\eta(-1)q^{2k}, & \text{if }k\text{ is odd},\\[6pt]
			-q^{2k+3}+q^{2k+2}+q^{2k+1}+q^{2k}, & \text{if }k\text{ is even}.
		\end{cases}
	\end{equation}

	To summarize, by equations \eqref{e5.5}, \eqref{e5.6}, \eqref{e5.7} and \eqref{e5.8}, we have
	\begin{align*}
		&N _{2,k}(M_2;M_2,\mu I)\\
		=&\frac{1}{\sharp M_{2}}\cdot\sum\limits_{y\in M_2}G_{2}(M_2,y)^k\\
		=&\frac{1}{q^4}\left(\sum\limits_{\substack{y= \lambda I,\atop \lambda\in\mathbb{F}_q}}+\sum\limits_{a_0\in\mathbb{F}_q}\sum\limits_{y\in M_2\atop y\sim L(a_0,0)}+\sum\limits_{a_1\in\mathbb{F}_q^*}\sum\limits_{y\in M_2\atop y\sim J(0,-a_1)}+\sum\limits_{a_0,a_1\in\mathbb{F}_q^*}\sum\limits_{y\in M_2\atop y\sim L(a_0,a_1)}\right)G_{2}(M_2,y)^k\psi({\rm tr}(-\mu y))\\
		=&\left\{
		\begin{array}{ll}
				\frac{1}{q^4}\left(\begin{array}{l}q^{4k}+q^{3k+3}-q^{3k}+q^{2k+1} \\+\eta(-1)^{\frac{k+3}{2}}\eta(\mu)\,q^{\frac{5k+3}{2}}(q+1)\end{array}\right)
			,&\text{if}\ k\ \text{is\;odd,}\\[12pt]
			\frac{1}{q^4}\left(\begin{array}{l}
			q^{4k}+q^{3k+3}-q^{3k}-\eta(-1)^{k/2}\,q^{\frac{5k+2}{2}}(q+1) \\-q^{2k+3}+q^{2k+2}+q^{2k+1}\end{array}
		\right)
			,&\text{if}\ k\ \text{is\;even.}\\
		\end{array}\right.
	\end{align*}
	\vskip 0.5 cm
\begin{rem}[Asymptotics]\label{5.2}
	By Theorem~\ref{1.3}, for $A=O$ and $A=\mu I$ ($\mu\in\mathbb F_q^*$)
	one has $N(A)=q^{4k-4}\bigl(1+O(q^{3-k})\bigr)$.  Hence these counts
	approach the average $q^{4k-4}$ as $k\to\infty$, and from
	$k\geqslant 4$ onward the main term suffices.
\end{rem}
	
	\vskip 0.5 cm

	\section{Additive energy and equidistribution of the square sumset}\label{s6}
	
Throughout this Section~$q$ is odd, $k\geqslant 1$, and we write
$N(A):=N_{2,k}(M_2;M_2,A)$ for $A\in M_2$.

The Remark in Section~\ref{s5} shows that at the two scalar targets $A=O$ and
$A=\mu I$ the count tends to the average, $N(A)\to q^{4k-4}$ as $k$
grows.  It is natural to ask whether a typical \emph{non-scalar}
target $A$ behaves the same way.  Theorem~\ref{1.3} does give $N(A)$
exactly, but for a general $A$ its size is hidden behind the
oscillating factor $\psi({\rm tr}(-yA))$, so the leading term is no
longer read off as directly as in the scalar case.  We therefore pass
from pointwise counts to a single global statistic --- the
additive energy --- which averages $N(A)^2$ over all targets at once.
Its minimal possible value is $q^{8k-4}$, attained precisely when
$N(A)$ is the constant $q^{4k-4}$; hence the closer $\mathsf E_{2,k}$
sits to $q^{8k-4}$, the nearer $N(A)$ is to the average for
most $A$. The proposition below makes this precise: it evaluates the energy in closed form.

We define the additive energy of the $k$-fold sumset of squares
$$\mathsf E_{2,k}:=\sum_{A\in M_2}N(A)^2.$$ 
It counts the
solutions of 
$$x_1^2+\cdots+x_k^2=y_1^2+\cdots+y_k^2,\ \ \ x_1,x_2,\dots,x_k,y_1,y_2,\dots,y_k\in M_2,$$ 
i.e.,
the collisions of two $k$-tuples of squares onto a common target.
	
\begin{prop}\label{6.1}
	For $q$ odd and $k\geqslant 1$, we have
	
		\begin{align*}
			\mathsf E_{2,k}&=\frac{1}{q^4}\sum_{y\in M_2}|G_2(M_2,y)|^{2k}\\
			&=q^{8k-4}+(q^3-1)q^{6k-4}+(q^2-1)q^{5k-3}+(q^4-2q^3+q)q^{4k-4}.
		\end{align*}

	In particular $\mathsf E_{2,k}=q^{8k-4}\big(1+O(q^{3-2k})\big)$.  The
	lead term $q^{8k-4}$ is exactly the perfectly uniform value, and the three
	lower-order terms measure, similarity type by similarity type, the
	excess concentration; already for $k\geqslant 2$ the energy is within
	$O(q^{3-2k})$ of minimal, so the square sumset is asymptotically
	equidistributed in quadratic mean.
\end{prop}

\bpf Recall from Section~\ref{s4} the maps 
$$\phi_2:\mathbb{U}\rightarrow M_{n},\ x\mapsto x^2,$$
and 
$$\varphi_2:\mathbb{U}^k\rightarrow  M_{ n},\ \ 
(x_1,x_2,\dots,x_k)\mapsto x_1^2+x_2^2+\cdots+x_k^2,$$
and in the present Section specialise to $\mathbb U=M_2$ (so $\sharp\mathbb U=q^4$)

 By equation \eqref{e4.1}, we have
	$$
		N(A)=(\sharp M_2)^k\,P_{\varphi_2}(A),
$$
where $P_{\varphi_2}(A)$ is the fiber counting function defined by equation \eqref{e3.1}. 
	Squaring and summing over $A\in M_2$, we have
	$$
		\sum_{A\in M_2}N(A)^2
		=(\sharp M_2)^{2k}\sum_{A\in M_2}P_{\varphi_2}(A)^2.
	$$

	By equation \eqref{e4.2}, we have
	$$
		P_{\varphi_2}(A)
		=\frac{1}{q^4}\sum_{y\in M_2}
		\widehat{P_{\varphi_2}}(\chi_y)\,\chi_y(A),
$$
	where $\chi_y(x)=\psi(\operatorname{tr}(xy^T))$ and
	$\widehat{P_{\varphi_2}}(\chi_y)=\sum_{x\in M_2}P_{\varphi_2}(x)
	\chi_y(x)$. 
	
	By Parseval's identity on the additive group $M_2,$ we have
	\[
	\sum_{A\in M_2}P_{\varphi_2}(A)^2
	=\frac1{q^4}\sum_{y\in M_2}|\widehat{P_{\varphi_2}}(\chi_y)|^2.
	\]
	Since $\widehat{P_{\varphi_2}}=(\widehat{P_{\phi_2}})^k$ and
	$\widehat{P_{\phi_2}}(\chi_y)=(\sharp M_2)^{-1}G_2(M_2,y)$
	(by equation \eqref{e4.3}, \eqref{e4.4} and Lemma \ref{2.2}), the factors
	$(\sharp M_2)^{2k}$ cancel and
	$$
	\mathsf E_{2,k}
	=\frac1{q^4}\sum_{y\in M_2}|G_2(M_2,y)|^{2k}.
	$$
	By equation \eqref{eG1}, \eqref{eG2}, \eqref{eG3}, \eqref{eG4} and \eqref{eG5}, we have
	\begin{align*}
	&\mathsf E_{2,k}\\
	=&\frac{1}{q^4}\cdot\sum\limits_{y\in M_2}|G_2(M_2,y)|^{2k}\\
	=&\frac{1}{q^4}\left(\sum\limits_{\substack{y= \lambda I,\atop \lambda\in\mathbb{F}_q}}+\sum\limits_{a_0\in\mathbb{F}_q}\sum\limits_{y\in M_2\atop y\sim L(a_0,0)}+\sum\limits_{a_1\in\mathbb{F}_q^*}\sum\limits_{y\in M_2\atop y\sim J(0,-a_1)}+\sum\limits_{a_0,a_1\in\mathbb{F}_q^*}\sum\limits_{y\in M_2\atop y\sim L(a_0,a_1)}\right)|G_2(M_2,y)|^{2k}\\
	=&\frac{1}{q^4}\left(q^{8k}+\left(\sum\limits_{\substack{y= \lambda I,\atop \lambda\in\mathbb{F}_q^*}}q^{4k}\right)+\left(\sum\limits_{a_0\in\mathbb{F}_q}\sum\limits_{y\in M_2\atop y\sim L(a_0,0)}q^{6k} \right)+\left(\sum\limits_{a_1\in\mathbb{F}_q^*}\sum\limits_{y\in M_2\atop y\sim J(0,-a_1)}q^{5k}\right)\right.\\
	&\left.  +\left(\sum\limits_{a_0,a_1\in\mathbb{F}_q^*}\sum\limits_{y\in M_2\atop y\sim L(a_0,a_1)}q^{4k}\right) \right)\\
	=&q^{8k-4}+(q^3-1)q^{6k-4}
	+(q^2-1)q^{5k-3}
	+(q^4-2q^3+q)q^{4k-4}.
	\end{align*}
	\qed
\epf
	\vskip 0.5 cm

\begin{rem}[Even characteristic]\label{6.3}
	The restriction to odd $q$ is essential rather than technical: the
	whole input from quadratic characters and Gauss sums
	(Theorems~\ref{2.8}, \ref{2.9} and \ref{2.10}), in particular the relation
	$G^2=\eta(-1)q$ that drives the case distinction in Section~\ref{s5},
	collapses when $p=2$.  The even-characteristic count is therefore a
	genuinely different problem and is not pursued here.
\end{rem}

\begin{rem}[The exunit count]\label{6.4}
	Define 
	$$M_n^{**}:=\{A\in M_n\,\big{|}\, A,\ I-A\in M_n^*\},\quad q\geqslant 3.$$
	We can study 
	$N_{e,k}(M_n;M_n^{**},A)$ for a general exponent $e\geqslant 1$
	(the linear case $e=1$ is already nontrivial), which extends
	results from the commutative residue class ring $\mathbb Z/m\mathbb Z$
	to the noncommutative matrix ring $M_n$.  It requires a separate
	enumeration of the exunit similarity classes and will be treated in a
	forthcoming paper.
\end{rem}

	\vskip 2mm

	\section*{Declarations}
	
	\textbf{Funding}: This work was supported by the National Natural Science Foundation of China (Grant Nos. 12071209 and 12231009) awarded to Qingzhong Ji.
	
	\textbf{Conflict of Interest}:
	The authors declare that there is no conflict of interest regarding the publication of this paper.
	
	\textbf{Ethics Approval}:
	Not applicable.
	
	\textbf{Informed Consent}:
	Not applicable.
	
	\textbf{Data Availability}:
	Not applicable.

\end{document}